\documentclass{article}
\usepackage[utf8]{inputenc}
\usepackage[letterpaper, margin=0.75in]{geometry}

\usepackage{amsmath}
\usepackage{amsfonts}
\usepackage{bm}
\usepackage{xcolor}
\usepackage{soul}
\usepackage{nomencl}
\makenomenclature

\usepackage{cancel}

\usepackage{subcaption}
\usepackage{bm}

\usepackage{graphicx}

\usepackage{titlesec}
\usepackage{authblk}

\makeatletter 
\renewcommand\paragraph{\@startsection{paragraph}{4}{\z@}%
            {-2.5ex\@plus -1ex \@minus -.25ex}%
            {1.25ex \@plus .25ex}%
            {\normalfont\normalsize\bfseries}}
\makeatother
\titleformat{\paragraph}
{\normalfont\normalsize\bfseries}{\theparagraph}{1em}{}
\titlespacing*{\paragraph}
{0pt}{3.25ex plus 1ex minus .2ex}{1.5ex plus .2ex}

\title{Conservative Time Dependent Bases for Legendre representation of the Vlasov--Poisson system}
\author[1,2]{Yi Han Toh}
\author[2]{Matthew Golden}
\author[2,3]{Andrew Kitterman}
\author[2]{Vadim Roytershteyn}
\author[2]{Gian Luca Delzanno}

\affil[1]{Department of Aerospace Engineering,
University of Michigan, Ann Arbor, MI, USA}

\affil[2]{T--5 Applied Mathematics and Plasma Physics Group,
Los Alamos National Laboratory, Los Alamos, NM, USA}

\affil[3]{Department of Mathematical and Statistical Sciences, University of Colorado Denver, 1201 Larimer St, Denver, Colorado, 80204, USA}

\begin{document}

\maketitle

\begin{abstract}
    Numerical solutions of plasma kinetic equations, such as the six-dimensional Vlasov--Maxwell system, are fundamentally limited by the high dimensionality of phase space and the large separation of dynamically active scales characteristic of most systems of interest. Reduced-order models (ROMs) built on time-dependent low-rank bases offer a viable path, but standard low-rank integrators do not conserve mass, momentum, and energy. Here, we develop a conservative low-rank ROM for the Vlasov--Poisson system discretized with a Legendre spectral method in velocity and a Fourier spectral method in space. Following the Conservative Time Dependent Bases (CTDB) framework, the first three Legendre coefficients, which carry density, momentum, and energy, are split from the expansion and evolved exactly, while the remaining kinetic modes are approximated by a low-rank factorization whose spatial and velocity bases adapt to the dynamics without an offline training step. We show that the conserved quantities are independent of how the higher modes are approximated, so that particle number and momentum are conserved to machine precision and energy to the accuracy of the time integrator, and that the ROM inherits the $L^2$ balance of the full-order Legendre method. Model verification on several test problems is presented.
\end{abstract}


\section{Introduction}
The development of numerical methods for the Vlasov equation is an active area of research, motivated by applications ranging from space weather modeling to nuclear fusion. Vlasov equations present many challenges, including nonlinearity, anisotropy, wide separation of spatial and temporal scales, and a six-dimensional (6D) phase space. Numerical methods can be classified by how they discretize phase space: particle methods, such as Particle-In-Cell (PIC); Eulerian-Vlasov methods; and transform (or spectral) methods. The most widely used technique is PIC, which evolves macro-particles sampled from the distribution function using Newton's equations coupled to electromagnetic fields discretized on a grid. PIC is simple, robust, and parallelizes efficiently, but the finite number of particles introduces statistical noise that decreases only slowly with particle count, which restricts it to applications that can tolerate low signal-to-noise ratios. Eulerian-Vlasov methods discretize phase space using finite difference \cite{SHIROTO201932,Carrie_Shadwick_2022}, finite element \cite{ZAKI1988184,KORMANN2025118290}, finite volume \cite{de4d0b17-d592-347b-85a3-6137e3ec77c8,VOGMAN2018877}, and discontinuous Galerkin \cite{Heath2012DGVlasovPoisson,Cheng2014EnergyConservingVA,Juno2018DGKineticPlasmas} techniques. These methods are free from statistical noise, but they require significant computational resources, which typically limits their application to problems with reduced dimensionality. Finally, transform methods project the velocity and/or spatial dependence of the distribution function onto an orthogonal basis such as Fourier \cite{KLIMAS1983270}, Hermite \cite{SCHUMER1998626}, Legendre \cite{MANZINI201682}, Chebyshev \cite{SHOUCRI197484}, and Laguerre \cite{Juno_Hakim_TenBarge_2025} functions. With a proper choice of basis, transform methods offer a compact representation, high accuracy, and the ability to transition seamlessly between fluid-like and kinetic representations. The latter property, sometimes referred to as fluid--kinetic coupling \cite{MANZINI201682}, allows a suitably chosen method to unify fluid and kinetic behavior within a single framework \cite{Comporeale2006,DELZANNO2015338,PengIvyBo2015SSfM,Vencels2016SpectralPlasmaSolver}, potentially alleviating the multiscale problem in computational plasma physics. Even so, transform methods remain computationally expensive when applied to practical problems.

To alleviate this cost, dynamical low-rank approximations of the Vlasov equation have been proposed and have garnered considerable interest recently \cite{Kormann2015,Einkemmer2018,Einkemmer2019,EINKEMMER2020109063}. For instance, dynamical low-rank integrators have been used to approximate the six-dimensional Vlasov equation using only three-dimensional advection problems. Related low-rank approaches have been developed for kinetic equations in regimes where the solution approaches fluid or diffusive limits \cite{Einkemmer2019_compflow,einkemmer2021asymptotic,peng2021high}, and they have been shown to retain important kinetic features such as filamentation \cite{EINKEMMER2020109063}.

These methods belong to a family of time-dependent basis (TDB) techniques, in which a matrix differential equation $\dot{M} = F(M)$ is approximated by a low-rank product $M \approx U \Sigma V^\top$ whose factors all evolve in time. The same construction has been discovered independently several times, as the Dynamical Low Rank Approximation \cite{koch2007dynamical}, as time-dependent bases, and as the dynamically bi-orthonormal decomposition (DBO) \cite{cheng2013dynamically,RAMEZANIAN2021113882}. 
DBO was originally proposed as a model-driven stochastic reduced-order modeling (ROM) technique \cite{patil2020real}. Because closed-form evolution equations for the low-rank factors follow from a variational principle, TDB methods do not require the expensive offline training data needed by data-driven approaches such as principal component analysis (PCA)-based reduction \cite{sutherland2009combustion,benner2015survey,mirgolbabaei2015reconstruction,owoyele2017toward,malik2021combustion}. The bases evolve with the solution, enabling adaptive low-rank representations and reducing the computational cost of large-scale problems such as reactive transport \cite{RAMEZANIAN2021113882}. For the Vlasov equation, TDBs exploit the low-rank separability between the spatial and velocity dependence of the distribution function.

One issue with dynamical low-rank integrators is that they do not necessarily preserve the physical structure of the equations; in particular, they fail to conserve mass, momentum, and energy for the Vlasov equation. Several remedies have been proposed. Rescaling the solution ensures mass conservation \cite{peng2020low}, but this cannot be extended to conserve momentum or energy simultaneously. Additionally, such approaches do not obey the underlying continuity equation for mass density, which could affect the integrator's long-time behavior \cite{Einkemmer2019}. A method based on Lagrange multipliers \cite{Einkemmer2019} enhances the conservative properties of the low-rank integrator by adding a correction at every integration step; however, it does not allow one to simultaneously conserve both density and momentum as well as the corresponding invariants. Einkemmer and Joseph \cite{EINKEMMER2021110495} developed a conservative dynamical low-rank integrator for the Vlasov--Poisson equations by reformulating the dynamical low-rank approximation in an appropriately weighted $L^2$ space and constraining the low-rank factors with a modified Petrov--Galerkin condition. However, the numerical discretization of the resulting equations conserves mass and momentum up to machine precision, but not energy, due to time integration error. Moreover, this integrator cannot be used if the desired computational rank is larger than the rank of the solution, in which case the standard, non-conservative unconventional integrator must be used instead. Macroscopic fluid models have also been evolved alongside kinetic solvers as a conservative correction to non-conservative low-rank tensor methods \cite{GuoQiu2024LoMaC}. This yields local conservation of mass, momentum, and energy up to machine precision, but requires the evolution of additional equations and the construction of a kinetic flux vector splitting; conservation is enforced through coupling with auxiliary macroscopic equations rather than arising intrinsically from the low-rank approximation.

Recently, Conservative Time Dependent Bases (CTDB) \cite{golden2026} were proposed for matrix differential equations whose invariants depend on only a sparse subset of the matrix entries. Those entries are split out of the factorization and evolved exactly, and only the remainder is compressed. For spectral discretizations in velocity that exhibit fluid--kinetic coupling, this subset is the first three velocity coefficients, so mass, momentum, and energy are unaffected by the low-rank approximation and no auxiliary equations are needed. CTDB was demonstrated in \cite{golden2026} for the asymmetrically-weighted (AW) Hermite discretization.

The goal of this paper is to apply this conservative splitting to the Legendre transform method \cite{MANZINI201682}. The Legendre method has several attractive properties compared to the more widely used Hermite-based transform \cite{DELZANNO2015338}. Its finite velocity domain makes it well suited for complex distributions far from local thermodynamic equilibrium; it conserves mass, momentum, and energy; and, with an appropriate treatment of the velocity boundary, it preserves the $L^2$ norm of the distribution function, implying favorable stability properties \cite{MANZINI201682,issan2026mixedhermitelegendrespectralmethod}. Similar to the AW Hermite basis, the Legendre expansion provides fluid--kinetic coupling: the first three Legendre coefficients determine the density, momentum, and kinetic energy. In this work, the TDB is therefore applied only to the Legendre modes $n \geq 3$, while the first three modes are evolved exactly. Writing the Legendre--Fourier discretization as a matrix differential equation shows directly that its conservation laws do not depend on how the modes $n \geq 3$ are approximated, and that the ROM inherits the $L^2$ balance of the full-order method. The method is tested on Landau damping, the two-stream instability, and the bump-on-tail instability, and compared against a TDB approximation without splitting and against full-order models with few Legendre modes.

The basis dynamics used in this work are an early form of the CTDB equations of \cite{golden2026}: the inverse of $\Sigma$ is regularized with a pseudo-inverse rather than Tikhonov regularization with evolved Cholesky factors, and time integration uses an explicit Runge--Kutta method rather than a symplectic one (Section~\ref{sec:basis_dynamics}). We nonetheless refer to the method as CTDB, since its conservation properties derive entirely from the splitting, which is identical in both.

The paper is organized as follows. Section~\ref{sec:methodology} introduces the Vlasov--Amp\`ere system and its Legendre discretization, writes the discretization as a matrix differential equation, proves its conservation and $L^2$ properties, and derives the low-rank equations of motion for the split system. Section~\ref{sec:summary} summarizes the resulting equations. Section~\ref{sec:numerics} presents numerical results for Landau damping, the two-stream instability, and the bump-on-tail instability. Conclusions are drawn in Section~\ref{sec:conclusion}.

\section{Methodology}
\label{sec:methodology}

\subsection{Governing equations}
\label{sec:governing}
We consider the 1D1V Vlasov--Amp\`ere system for the distribution functions $f^s(x,v,t)$ of species $s$ with charge $q^s$ and mass $m^s$, coupled to the self-consistent electric field $E(x,t)$,
\begin{subequations}
\begin{align}
    &\partial_t f^s + v\, \partial_x f^s + \frac{q^s}{m^s} E\, \partial_v f^s = 0, \label{eq:fs_evolve}\\
    &\epsilon_0\, \partial_t E = -J + c(t), \label{eq:Ampere_cont}
\end{align}
\end{subequations}
where $\epsilon_0$ is the permittivity of free space. The charge and current densities are velocity moments of the distribution functions,
\begin{align}
    \rho(x,t) = \sum_s q^s \int_{-\infty}^{\infty} f^s\, dv + \rho_0,
    && J(x,t) = \sum_s q^s \int_{-\infty}^{\infty} v f^s\, dv,
\end{align}
where $\rho_0$ is a constant neutralizing background that represents the immobile ions in the single-species problems of Section~\ref{sec:numerics}. Amp\`ere's law is equivalent to Gauss's law
\begin{equation} \label{eq:Poisson}
    \partial_x E = \frac{\rho}{\epsilon_0},
\end{equation}
provided that Eq.~\eqref{eq:Poisson} holds at $t=0$. To see this, take the zeroth velocity moment of Eq.~\eqref{eq:fs_evolve}, multiply by $q^s$, and sum over species to obtain the continuity equation $\partial_t \rho + \partial_x J = 0$. Then $\partial_t(\epsilon_0 \partial_x E - \rho) = -\partial_x J + \partial_x J = 0$. On a periodic domain of length $L$, Eq.~\eqref{eq:Poisson} requires $\rho$ to have zero mean and determines $E$ only up to a constant. We take $E$ to have zero spatial mean, which fixes $c(t) = L^{-1}\int_0^L J\, dx$. We evolve $E$ with Amp\`ere's law and use Gauss's law only to initialize it.

\subsection{Legendre decomposition}
\label{sec:legendre}
Following \cite{MANZINI201682}, the distribution function of each species is expanded in Legendre polynomials on the finite velocity interval $[v_a^s, v_b^s] = [u^s - \alpha^s, u^s + \alpha^s]$,
\begin{align} \label{eq:f_decomp}
    &f^s(x,v,t) = \sum_{n=0}^{N_L-1} C^s_n(x,t)\, \phi^s_n(v),
    &&\phi^s_n(v) = \sqrt{\frac{2n+1}{2\alpha^s}}\, L_n\!\left(\frac{v - u^s}{\alpha^s}\right).
\end{align}
Here $u^s$ is the center and $\alpha^s$ the half-width of the velocity domain, typically chosen as several thermal speeds so that $f^s$ is negligible at $v_a^s$ and $v_b^s$. $L_n$ is the $n$th Legendre polynomial, generated by the recurrence relation \cite{abramowitz1964handbook}
\begin{align}
    L_0(\eta)=1, && L_1(\eta)=\eta, && (n+1) L_{n+1}(\eta) = (2n+1) \eta L_{n}(\eta) - n L_{n-1}(\eta) \ \ \text{ for } n\geq 1.
\end{align}
The Legendre polynomials are orthogonal on the canonical interval $[-1,1]$ with the normalization
\begin{equation} \label{eq:Legendre_norm}
    \int^1_{-1}L_m(\eta)L_n(\eta)\,d\eta = \frac{2}{2n+1}\delta_{mn},
\end{equation}
so the rescaled functions $\phi^s_n$ are orthonormal on the physical velocity domain,
\begin{equation} \label{eq:orthogonal}
    \int^{v_b^s}_{v_a^s} \phi^s_m(v)\,\phi^s_n(v)\, dv = \delta_{mn},
\end{equation}
and $C_n^s = \int_{v_a^s}^{v_b^s} f^s \phi_n^s\, dv$.

The evolution equations for the Legendre coefficients $C^s_n(x,t)$ are obtained by integrating Eq.~\eqref{eq:fs_evolve} against $\phi^s_n$. Two identities of the basis functions are required, both following from the Legendre recurrence,
\begin{subequations}
\begin{align}
    & v\, \phi^s_n = u^s\phi^s_n + \alpha^s\left(\sigma_{n+1} \phi^s_{n+1} + \sigma_{n}\phi^s_{n-1}\right), && \sigma_n \equiv \frac{n}{\sqrt{(2n+1)(2n-1)}},\\
    & \partial_v \phi^s_n = \frac{1}{\alpha^s}\sum_{m=0}^{n-1} \sigma_{mn}\, \phi^s_m, && \sigma_{mn} \equiv \mathcal{P}_{m+n} \sqrt{(2m+1)(2n+1)}, && \mathcal{P}_{r} \equiv \begin{cases}
1, & \text{if } r \text{ is odd}, \\
0, & \text{otherwise}.
\end{cases}
\end{align}
\end{subequations}
Note that $\sigma_{mn}$ is symmetric and vanishes whenever $m+n$ is even. Projecting Eq.~\eqref{eq:fs_evolve} onto $\phi_n^s$ and integrating the field term by parts gives
\begin{equation}
    \partial_t C_n^s + u^s \partial_x C_n^s + \alpha^s \sigma_{n+1} \partial_x C_{n+1}^s + \alpha^s \sigma_{n} \partial_x C_{n-1}^s + \frac{q^s}{m^s} E \left( \delta_v[f^s \phi^s_n] - \frac{1}{\alpha^s}\sum_{m=0}^{n-1} \sigma_{mn} C_m^s\right) = 0,
\end{equation}
for $n = 0, \dots, N_L-1$, where the expansion is closed by truncation, $C^s_{-1} = C^s_{N_L} = 0$. The velocity boundary enters through
\begin{equation}
    \delta_v [f^s \phi^s_n] \equiv f^s(x,v^s_b,t)\,\phi^s_n(v^s_b)-f^s(x,v^s_a,t)\,\phi^s_n(v^s_a).
\end{equation}
Although the exact distribution function is negligible at $v_a^s$ and $v_b^s$, the truncated expansion generally does not vanish there. Evaluating $\delta_v$ with the truncated expansion and using $L_n(\pm 1) = (\pm 1)^n$ gives
\begin{equation} \label{eq:delta_v}
    \delta_v [f^s \phi^s_n] = \sum^{N_L-1}_{m=0}C^s_{m}\left[\phi^s_{m}(v^s_b)\phi^s_n(v^s_b) - \phi^s_{m}(v^s_a)\phi^s_n(v^s_a)\right]
    = \frac{1}{\alpha^s}\sum^{N_L-1}_{m=0} \sigma_{mn} C^s_{m}.
\end{equation}
Following \cite{MANZINI201682}, the boundary contribution is weighted by a coefficient $\gamma_n$, and an artificial collision operator $\mathcal{C}$ is added to the right-hand side to dissipate structure at the grid scale in velocity,
\begin{equation} \label{eq:Legendre_evolve}
    \partial_t C_n^s + u^s \partial_x C_n^s + \alpha^s \sigma_{n+1} \partial_x C_{n+1}^s + \alpha^s \sigma_{n} \partial_x C_{n-1}^s + \frac{q^s}{m^s} E \left( \gamma_n \delta_v[f^s \phi^s_n] - \frac{1}{\alpha^s}\sum_{m=0}^{n-1} \sigma_{mn} C_m^s\right) = \mathcal{C}(C^s_n),
\end{equation}
with
\begin{equation} \label{eq:collision}
    \mathcal{C}(C_n^s) =-\nu^s \frac{n(n-1)(n-2)}{N_L^3}C^s_n,
\end{equation}
where $\nu^s$ is an artificial collision frequency that may vary between species. The choice $\gamma_n = 1$ is the exact Galerkin projection, and $\gamma_n = 0$ corresponds to imposing $f^s = 0$ at the velocity boundaries. The uniform choice $\gamma_n = 1/2$ makes the method $L^2$ stable \cite{MANZINI201682} (Section~\ref{sec:L2_FOM}), but it breaks conservation of mass, momentum, and energy, because the boundary term then enters the equations for $C_0^s$, $C_1^s$, and $C_2^s$. Conservation is restored by taking $\gamma_n = 0$ for $n \leq 2$ and $\gamma_n = 1/2$ otherwise \cite{MANZINI201682}, at the cost of a boundary residual in the $L^2$ balance that we quantify in Section~\ref{sec:L2_FOM}. We use this choice throughout. The collision operator vanishes for $n \leq 2$, so it does not affect conservation; its role is to damp the highest Legendre modes, controlling filamentation and mitigating recurrence.

\subsection{Matrix formulation and conservation laws}
\label{sec:matrix}
Space is discretized with a Fourier pseudo-spectral method on $N_x$ uniformly spaced points of the periodic domain $[0, L)$. Collecting the coefficients into matrices ${\bf C}^s \in \mathbb{R}^{N_L \times N_x}$, whose row $n$ holds $C_n^s$ at the grid points, Eq.~\eqref{eq:Legendre_evolve} becomes the matrix differential equation
\begin{equation} \label{eq:Legendre_evolve_matrix}
    \frac{d}{dt} \mathbf{C}^s = F^s(\mathbf{C}^s) \equiv -\mathbb{A}^s \mathbf{C}^s \mathbb{D}  + \frac{q^s}{m^s\alpha^s} \mathbb{B} \mathbf{C}^s \mathbb{E} + \mathbb{Q}^s\mathbf{C}^s.
\end{equation}
Velocity operators multiply from the left and are defined by
\begin{subequations}
\begin{align}
    &(\mathbb{A}^s \mathbf{C}^s)_n = u^s C_n^s + \alpha^s \sigma_{n+1} C_{n+1}^s + \alpha^s \sigma_{n} C_{n-1}^s,\\
    &(\mathbb{B} \mathbf{C}^s)_n = \sum_{m=0}^{n-1} \sigma_{mn} C_m^s - \gamma_n \sum_{m=0}^{N_L - 1} \sigma_{mn} C^s_m,\\
    &(\mathbb{Q}^s \mathbf{C}^s)_n = - \nu^s \frac{n(n-1)(n-2)}{N_L^3} C^s_n,
\end{align}
\end{subequations}
where the second line uses Eq.~\eqref{eq:delta_v}. The matrix $\mathbb{A}^s$ is symmetric and tridiagonal, and $\mathbb{Q}^s$ is diagonal. Spatial operators multiply from the right: $\mathbb{D} \in \mathbb{R}^{N_x \times N_x}$ is the Fourier differentiation matrix acting on rows, $(\mathbf{C}^s \mathbb{D})_n = \partial_x C^s_n$, and $\mathbb{E} = \mathrm{diag}(\mathbf{E})\,\mathbb{P}$ multiplies pointwise by the grid electric field $\mathbf{E} \in \mathbb{R}^{N_x}$ and then applies two-thirds dealiasing $\mathbb{P}$ \cite{orszag1971elimination}. The matrix $\mathbb{D}$ is skew-symmetric and annihilates constants, and $\mathbb{P}$ is a symmetric projection that retains the zero mode. With ${\bf 1}$ the vector of ones, this gives
\begin{align} \label{eq:spatial_facts}
    \mathbb{D}{\bf 1} = \mathbb{D}^\top{\bf 1} = {\bf 0}, && \mathbb{E}{\bf 1} = \mathbf{E}.
\end{align}
The discrete charge and current densities follow directly from the expansion \eqref{eq:f_decomp} with $\int \phi_0^s\,dv = \sqrt{2\alpha^s}$, $\int v\phi_0^s\,dv = u^s\sqrt{2\alpha^s}$, and $\int v\phi_1^s\,dv = \alpha^s\sqrt{2\alpha^s/3}$,
\begin{align}\label{eq:cons_rhoJ}
    \boldsymbol\rho = \sum_s \boldsymbol\rho^s + \rho_0 {\bf 1}, \qquad
    \boldsymbol\rho^s = q^s\sqrt{2\alpha^s}\,\mathbf C^{s\top}\mathbf e_0,
    \qquad
    \mathbf J = \sum_s q^s\sqrt{2\alpha^s}\,\mathbf C^{s\top}
    \Big(u^s\mathbf e_0 + \tfrac{\alpha^s}{\sqrt3}\,\mathbf e_1\Big),
\end{align}
where ${\bf e}_n$ is the $n$th canonical basis vector of $\mathbb{R}^{N_L}$. The field evolves by the discrete Amp\`ere law
\begin{equation} \label{eq:Ampere_discrete}
    \epsilon_0\dot{\mathbf E} = -\mathbf J + c\,\mathbf 1, \qquad c = \frac{\mathbf 1^\top\mathbf J}{N_x},
\end{equation}
so that $\mathbf 1^\top\mathbf E = 0$ for all time. Since $\mathbb{E}$ depends on $\mathbf{C}^s$ through Eq.~\eqref{eq:Ampere_discrete}, Eq.~\eqref{eq:Legendre_evolve_matrix} is nonlinear.

The total particle number of each species, the total momentum, and the total energy depend only on $C_0^s$, $C_1^s$, $C_2^s$, and $\mathbf{E}$, because $\int v^k \phi_n^s\, dv = 0$ for $n > k$. These quantities are conserved by Eqs.~\eqref{eq:Legendre_evolve_matrix} and \eqref{eq:Ampere_discrete}, as shown in Appendix~\ref{app:conservation}. The proof uses only three properties: $\mathbb{D}\mathbf{1} = \mathbf{0}$, rows $0$--$2$ of $\mathbb{Q}^s$ vanish, and, with $\gamma_n = 0$ for $n \leq 2$, rows $0$--$2$ of $\mathbb{B}$ involve only lower modes. The higher modes $n \geq 3$ therefore enter the evolution of the conserved quantities only through the advection term, which vanishes when summed over the periodic domain. Conservation is thus independent of how the modes $n\ge3$ are approximated, which permits the low-rank treatment of those modes in Section~\ref{sec:CTDB} without loss of conservation. Particle number and momentum, as well as the discrete Gauss law, are linear in the state and are preserved exactly by any Runge--Kutta method. The energy is quadratic in $\mathbf E$ and is preserved exactly only by integrators that conserve quadratic invariants, such as the implicit midpoint method used in \cite{golden2026}; with the explicit fourth-order Runge--Kutta method used here it is conserved to the accuracy of the time integrator.

\subsection{$L^2$ balance of the full-order model}
\label{sec:L2_FOM}
By the orthonormality \eqref{eq:orthogonal}, the squared $L^2$ norm of the distribution function is
\begin{equation}
    \|f^s\|^2_{L^2} = \int_0^L \int_{v_a^s}^{v_b^s} |f^s|^2\, dv\, dx = \sum_{n=0}^{N_L-1}\int_0^L |C_n^s|^2\, dx \approx \Delta x\, \| \mathbf{C}^s \|^2,
\end{equation}
where $\|\mathbf{C}\|^2 = \mathrm{tr}(\mathbf{C}^\top\mathbf{C})$ is the Frobenius norm. From Eq.~\eqref{eq:Legendre_evolve_matrix},
\begin{equation} \label{eq:dC2_dt}
    \frac{d}{dt}\frac12 \|\mathbf{C}^s\|^2 = \mathrm{tr}\left(\mathbf{C}^{s\top} F^s(\mathbf{C}^s)\right)
    = -\mathrm{tr}\left(\mathbf{C}^{s\top}\mathbb{A}^s\mathbf{C}^s\mathbb{D}\right) + \frac{q^s}{m^s\alpha^s}\mathrm{tr}\left(\mathbf{C}^{s\top}\mathbb{B}\mathbf{C}^s\mathbb{E}\right) + \mathrm{tr}\left(\mathbf{C}^{s\top}\mathbb{Q}^s\mathbf{C}^s\right).
\end{equation}
The transport term vanishes because $\mathbf{C}^{s\top}\mathbb{A}^s\mathbf{C}^s$ is symmetric and $\mathbb{D}$ is skew-symmetric. The collision term is non-positive. For the field term, note that $\mathbf{C}^s$ remains in the range of the dealiasing projection if it starts there, so $\mathrm{tr}(\mathbf{C}^{s\top}\mathbb{B}\mathbf{C}^s\mathrm{diag}(\mathbf{E})\mathbb{P}) = \sum_j E_j\, \mathbf{c}_j^\top \mathbb{B}\, \mathbf{c}_j$, where $\mathbf{c}_j$ is the $j$th column of $\mathbf{C}^s$. Because $\sigma_{mn}$ is symmetric with zero diagonal, $\sum_n c_n \sum_{m<n}\sigma_{mn}c_m = \frac12\sum_{m,n}\sigma_{mn}c_m c_n$, and with Eq.~\eqref{eq:delta_v},
\begin{equation}
    \frac{q^s}{m^s\alpha^s}\,\mathbf{c}_j^\top \mathbb{B}\, \mathbf{c}_j = \frac{q^s}{m^s}\sum_{n=0}^{N_L-1}\left(\frac12 - \gamma_n\right) C^s_n\, \delta_v[f^s\phi^s_n],
\end{equation}
evaluated at $x_j$. Collecting terms,
\begin{equation} \label{eq:L2_balance}
    \frac{d}{dt}\frac12 \|\mathbf{C}^s\|^2 = \frac{q^s}{m^s}\sum_{j}E_j \sum_{n=0}^{N_L-1}\left(\frac12 - \gamma_n\right) C^s_n\, \delta_v[f^s\phi^s_n]\Big|_{x_j}
    - \sum_{n=0}^{N_L-1}\nu^s\frac{n(n-1)(n-2)}{N_L^3}\,\|\mathbf{e}_n^\top\mathbf{C}^s\|^2.
\end{equation}
For the uniform choice $\gamma_n = 1/2$ the field term vanishes identically and $\|\mathbf{C}^s\|$ is non-increasing; it is constant when $\nu^s = 0$ \cite{MANZINI201682}. For the conservative choice $\gamma_n = 0$, $n \leq 2$, only the first three terms of the sum survive, and the residual is proportional to the values of the truncated distribution function at the velocity boundaries. This residual vanishes as the velocity domain is widened, and in practice the $L^2$ norm remains nearly constant for the problems of Section~\ref{sec:numerics}.

\subsection{Conservative splitting and low-rank approximation}
\label{sec:CTDB}
Following \cite{golden2026}, we split the Legendre coefficients into the modes that enter the conserved quantities and the remainder. Let $\overline{\Pi} \in \mathbb{R}^{3 \times N_L}$ and $\widehat{\Pi} \in \mathbb{R}^{(N_L - 3)\times N_L}$ select rows $0$--$2$ and rows $3$--$(N_L-1)$ of the identity, respectively. Dropping the species index for brevity,
\begin{align}
    &\mathbf{C} = \overline{\Pi}^\top \overline{\mathbf{C}} + \widehat{\Pi}^\top \widehat{\mathbf{C}},
    && \frac{d}{dt}\overline{\mathbf{C}} = \overline{\Pi}\, F(\mathbf{C}),
    && \frac{d}{dt}\widehat{\mathbf{C}} = \widehat{F} \equiv \widehat{\Pi}\, F(\mathbf{C}).
\end{align}
The conserved quantities depend only on $\overline{\mathbf{C}}$ and $\mathbf{E}$, and by Section~\ref{sec:matrix} their conservation holds for any $\widehat{\mathbf{C}}$. We therefore approximate only the kinetic modes with a time-dependent low-rank factorization,
\begin{equation} \label{eq:lowrank}
    \widehat{\mathbf{C}}(t) \approx \mathbf{U}(t)\, \Sigma(t)\, \mathbf{V}^\top(t),
\end{equation}
where $\mathbf{U} \in \mathbb{R}^{(N_L-3) \times r}$ holds orthonormal Legendre modes, $\mathbf{V} \in \mathbb{R}^{N_x \times r}$ holds orthonormal spatial modes, $\mathbf{U}^\top\mathbf{U} = \mathbf{V}^\top\mathbf{V} = I$, and $\Sigma \in \mathbb{R}^{r\times r}$ couples them. All three factors depend on time, allowing them to adapt to changes in the dynamics. $\Sigma$ is initialized diagonal from a truncated singular value decomposition of $\widehat{\mathbf{C}}(0)$, but it generally becomes dense as it evolves.

The two blocks remain coupled. Because $\overline{\Pi}\mathbb{B}\widehat{\Pi}^\top = 0$ when $\gamma_n = 0$ for $n \leq 2$, and $\overline{\Pi}\mathbb{Q} = 0$, the kinetic modes enter the dynamics of $\overline{\mathbf{C}}$ only through a single advection coupling of $C_2$ to $C_3$. Conversely, $\overline{\mathbf{C}}$ enters $\widehat{F}$ through $\widehat{\Pi}\mathbb{A}\overline{\Pi}^\top$, which couples $C_3$ to $C_2$, and through $\widehat{\Pi}\mathbb{B}\overline{\Pi}^\top$, whose entries are $(1-\gamma_n)\sigma_{mn}$ for $n \geq 3$ and $m \leq 2$. Both couplings are included automatically by evaluating $\widehat{F}$ at $\mathbf{C} = \overline{\Pi}^\top \overline{\mathbf{C}} + \widehat{\Pi}^\top \mathbf{U}\Sigma\mathbf{V}^\top$. We refer to this split method as CTDB, and to the low-rank approximation of the full matrix $\mathbf{C}$ without splitting as TDB. The latter corresponds to $\overline{\Pi}$ empty and $\widehat{\Pi} = I$.

\subsection{Basis dynamics from a variational principle}
\label{sec:basis_dynamics}
A key property of the method is that evolution equations for the factors in Eq.~\eqref{eq:lowrank} can be obtained in closed form. We require that the time derivative of the factorization be the best approximation of $\widehat{F}$ in the Frobenius norm,
\begin{equation} \label{eq:G_eqn}
    \min_{\dot{\mathbf{U}}, \dot\Sigma, \dot{\mathbf{V}}} \left\| \frac{d}{dt}\left(\mathbf{U}\Sigma\mathbf{V}^\top\right) - \widehat{F} \right\|^2
    \quad \text{subject to} \quad \mathbf{U}^\top \mathbf{U} = \mathbf{V}^\top\mathbf{V} = I.
\end{equation}
Differentiating the constraints gives $\dot{\mathbf{U}}^\top\mathbf{U} + \mathbf{U}^\top\dot{\mathbf{U}} = 0$ and $\dot{\mathbf{V}}^\top\mathbf{V} + \mathbf{V}^\top\dot{\mathbf{V}} = 0$. The factorization is not unique, since $\mathbf{U}\Sigma\mathbf{V}^\top = (\mathbf{U}R)(R^\top\Sigma S)(\mathbf{V}S)^\top$ for any orthogonal $R(t)$ and $S(t)$. This freedom is removed by the dynamically orthogonal condition $\mathbf{U}^\top\dot{\mathbf{U}} = \mathbf{V}^\top\dot{\mathbf{V}} = 0$, which requires the bases to evolve orthogonally to their current subspaces \cite{RAMEZANIAN2021113882}. Enforcing the constraints with Lagrange multipliers, the stationarity conditions of Eq.~\eqref{eq:G_eqn} give the closed-form evolution equations \cite{RAMEZANIAN2021113882}
\begin{subequations} \label{eq:TDB}
\begin{align}
    &\dot{\Sigma}=\mathbf{U}^\top \widehat{F}\, \mathbf{V}, \label{eq:dS/dt}\\
    &\dot{\mathbf{U}}=\left(I-\mathbf{U}\mathbf{U}^\top\right)\widehat{F}\, \mathbf{V} \Sigma^{-1}, \label{eq:dU/dt}\\
    &\dot{\mathbf{V}}=\left(I-\mathbf{V}\mathbf{V}^\top\right)\widehat{F}^\top \mathbf{U} \Sigma^{-\top}. \label{eq:dV/dt}
\end{align}
\end{subequations}
Equations~\eqref{eq:dU/dt} and \eqref{eq:dV/dt} evolve the Legendre and spatial modes, and Eq.~\eqref{eq:dS/dt} is the ROM for the spatial-velocity correlations projected onto these modes. The projections $(I - \mathbf{U}\mathbf{U}^\top)$ and $(I - \mathbf{V}\mathbf{V}^\top)$ make the role of the dynamically orthogonal condition explicit. Decomposing $\widehat{F}\mathbf{V}\Sigma^{-1}$ into a component inside the span of $\mathbf{U}$ and a component orthogonal to it, only the orthogonal component rotates the basis, while the component inside the subspace is absorbed into $\dot\Sigma$. The same holds for $\mathbf{V}$. Since $\mathbf{U}$, $\Sigma$, and $\mathbf{V}$ are evolved in place of $\widehat{\mathbf{C}}$, the ROM is intrusive.

The inverse $\Sigma^{-1}$ does not exist when $\Sigma$ is rank deficient, which occurs whenever the solution has lower rank than $r$, and small singular values allow $\dot{\mathbf{U}}$ and $\dot{\mathbf{V}}$ to become arbitrarily large. Some regularization is therefore necessary. In the CTDB equations of \cite{golden2026}, the variational principle \eqref{eq:G_eqn} is augmented with Tikhonov penalties on $\|\dot{\mathbf{U}}\|^2$ and $\|\dot{\mathbf{V}}\|^2$, which replaces $\Sigma^{-1}$ with $\Sigma^\top(\Sigma\Sigma^\top + \mu^2 I)^{-1}$, a smooth filter of the singular values. The implementation used in this work predates that formulation and instead replaces $\Sigma^{-1}$ with the Moore--Penrose pseudo-inverse $\Sigma^{+}$, computed with JAX. Singular values below a relative cutoff $\tau$ times the largest singular value are discarded, a hard filter of the singular values. Increasing $\tau$ improves numerical stability at low rank at the cost of accuracy; the values used are reported for each problem in Section~\ref{sec:numerics}. Our implementation also differs from \cite{golden2026} in that Eqs.~\eqref{eq:dU/dt} and \eqref{eq:dV/dt} are integrated directly, without the skew-symmetric reformulation or evolved Cholesky factors, so the orthonormality of $\mathbf{U}$ and $\mathbf{V}$ is maintained only to the accuracy of the time integrator. None of these choices affects the conservation of particle number, momentum, and energy, which follows from the splitting alone.

\subsection{$L^2$ balance of the reduced-order model}
\label{sec:L2_ROM}
The ROM inherits the $L^2$ balance \eqref{eq:L2_balance} of the full-order model. If $\mathbf{U}$ and $\mathbf{V}$ are orthonormal, then $\|\mathbf{U}\Sigma\mathbf{V}^\top\| = \|\Sigma\|$, and Eq.~\eqref{eq:dS/dt} gives
\begin{equation}
    \frac{d}{dt}\frac12\|\mathbf{U}\Sigma\mathbf{V}^\top\|^2 = \mathrm{tr}\left(\Sigma^\top \dot\Sigma\right) = \mathrm{tr}\left(\Sigma^\top\mathbf{U}^\top\widehat{F}\mathbf{V}\right) = \mathrm{tr}\left(\mathbf{V}\Sigma^\top\mathbf{U}^\top\widehat{F}\right).
\end{equation}
Adding the exactly evolved block, $\frac{d}{dt}\frac12\|\overline{\mathbf{C}}\|^2 = \mathrm{tr}(\overline{\mathbf{C}}^\top \overline{\Pi}F(\mathbf{C}))$, yields
\begin{equation}
    \frac{d}{dt}\frac12\left(\|\overline{\mathbf{C}}\|^2 + \|\mathbf{U}\Sigma\mathbf{V}^\top\|^2\right) = \mathrm{tr}\left(\mathbf{C}^\top F(\mathbf{C})\right), \qquad \mathbf{C} = \overline{\Pi}^\top \overline{\mathbf{C}} + \widehat{\Pi}^\top \mathbf{U}\Sigma\mathbf{V}^\top,
\end{equation}
which is exactly the right-hand side of Eq.~\eqref{eq:dC2_dt} evaluated at the reduced state. Every bound on $\mathrm{tr}(\mathbf{C}^\top F(\mathbf{C}))$ derived in Section~\ref{sec:L2_FOM} holds for an arbitrary state and therefore carries over to the ROM. This result does not involve $\Sigma^{-1}$, so it is unaffected by the choice of regularization, and it also holds for the Tikhonov-regularized CTDB equations, for which Eq.~\eqref{eq:dS/dt} is unchanged.

\subsection{Computational cost}
The primary computational advantage of TDBs is that the velocity and spatial dependence of the distribution function $f^s$, or equivalently of the Legendre coefficients $\mathbf{C}^s$, are evolved separately. As a result, a full 3D3V problem no longer requires evolving a six-dimensional object with $\mathcal{O}(N^6)$ degrees of freedom (assuming a single species and $N_x = N_y = N_z = N_{v_x} = N_{v_y} = N_{v_z} = N$). Instead, the TDB formulation evolves and stores only $2rN^3 + r^2$ unknowns per species, where $r$ is the chosen rank. Since $r \ll N^3$ in practice, the cost scales approximately as $\mathcal{O}(2rN^3)$. CTDB evolves approximately $(2r-3)N^3+(r-3)^2$ unknowns when the rank of the factorization is reduced by three to account for the separate evolution of $C_0$, $C_1$, and $C_2$. This can provide significant savings in memory and input/output (I/O), particularly for high-dimensional kinetic problems that require high-performance computing (HPC), where power constraints in future architectures emphasize the need to minimize data movement, memory usage, and I/O \cite{osti_1341724}. Additionally, with fewer variables to evolve, the ROM may outperform the FOM; this is examined in Section~\ref{subsect:landau} using the Landau damping test case.

\section{Summary of equations}
\label{sec:summary}
The CTDB equations evolved for each species are summarized below, with the species index suppressed on $\mathbf{U}$, $\Sigma$, and $\mathbf{V}$. The exactly evolved modes satisfy
\begin{subequations} \label{eq:summary}
\begin{align}
    &\partial_t C_0 = -u\,\partial_x C_0 - \alpha\sigma_1\partial_x C_1, \label{eq:dC2_dt_2}\\
    &\partial_t C_1 = -u\,\partial_x C_1 - \alpha\left(\sigma_2\partial_x C_2 + \sigma_1\partial_x C_0\right) + \frac{q}{m}\frac{\sqrt{3}}{\alpha} E\, C_0,\\
    &\partial_t C_2 = -u\,\partial_x C_2 - \alpha\left(\sigma_3\partial_x \widehat{C}_3 + \sigma_2\partial_x C_1\right) + \frac{q}{m}\frac{\sqrt{15}}{\alpha} E\, C_1,
\end{align}
where $\sigma_1 = 1/\sqrt{3}$, $\sigma_2 = 2/\sqrt{15}$, $\sigma_3 = 3/\sqrt{35}$, products with $E$ are dealiased, and $\widehat{C}_3 = \mathbf{e}_0^\top\mathbf{U}\Sigma\mathbf{V}^\top$ is the first row of the low-rank factorization. The low-rank factors satisfy
\begin{align}
    &\dot{\Sigma}=\mathbf{U}^\top \widehat{F}\, \mathbf{V}, \label{eq:dS/dt_2}\\
    &\dot{\mathbf{U}}=\left(I-\mathbf{U}\mathbf{U}^\top\right)\widehat{F}\, \mathbf{V} \Sigma^{+}, \label{eq:dU/dt_2}\\
    &\dot{\mathbf{V}}=\left(I-\mathbf{V}\mathbf{V}^\top\right)\widehat{F}^\top \mathbf{U} \Sigma^{+\top}, \label{eq:dV/dt_2}
\end{align}
and the electric field satisfies Amp\`ere's law,
\begin{equation} \label{eq:Ampere}
    \epsilon_0\,\partial_t E = -\sum_s q^s \sqrt{2\alpha^s} \left( u^s C_0^s + \frac{\alpha^s}{\sqrt{3}} C_1^s \right) + c(t).
\end{equation}
\end{subequations}
The products $\widehat{F}\mathbf{V}$ and $\mathbf{U}^\top\widehat{F}$ are computed without forming any $N_L \times N_x$ matrix. Writing $\widehat{\mathbb{X}} = \widehat{\Pi}\mathbb{X}\widehat{\Pi}^\top$ and $\widehat{\mathbb{X}}_c = \widehat{\Pi}\mathbb{X}\overline{\Pi}^\top$ for the velocity operators $\mathbb{X} \in \{\mathbb{A}, \mathbb{B}, \mathbb{Q}\}$,
\begin{subequations}
\begin{align}
    \widehat{F}\mathbf{V} &= -\widehat{\mathbb{A}}_c\overline{\mathbf{C}}(\mathbb{D}\mathbf{V}) - \widehat{\mathbb{A}}\mathbf{U}\Sigma(\mathbf{V}^\top\mathbb{D}\mathbf{V}) + \frac{q}{m\alpha}\left[\widehat{\mathbb{B}}_c\overline{\mathbf{C}}(\mathbb{E}\mathbf{V}) + \widehat{\mathbb{B}}\mathbf{U}\Sigma(\mathbf{V}^\top\mathbb{E}\mathbf{V})\right] + \widehat{\mathbb{Q}}\mathbf{U}\Sigma,\\
    \mathbf{U}^\top\widehat{F} &= -(\mathbf{U}^\top\widehat{\mathbb{A}}_c)\overline{\mathbf{C}}\mathbb{D} - (\mathbf{U}^\top\widehat{\mathbb{A}}\mathbf{U})\Sigma\mathbf{V}^\top\mathbb{D} + \frac{q}{m\alpha}\left[(\mathbf{U}^\top\widehat{\mathbb{B}}_c)\overline{\mathbf{C}}\mathbb{E} + (\mathbf{U}^\top\widehat{\mathbb{B}}\mathbf{U})\Sigma\mathbf{V}^\top\mathbb{E}\right] + (\mathbf{U}^\top\widehat{\mathbb{Q}}\mathbf{U})\Sigma\mathbf{V}^\top,
\end{align}
\end{subequations}
and $\widehat{F}^\top\mathbf{U} = (\mathbf{U}^\top\widehat{F})^\top$. The only nonzero entry of $\widehat{\mathbb{A}}_c$ couples $C_3$ to $C_2$, and the entries of $\widehat{\mathbb{B}}_c$ are $(1-\gamma_n)\sigma_{mn}$ for $n\geq 3$, $m \leq 2$. For TDB without splitting, $\overline{\mathbf{C}}$ is absent and the hatted operators are the full $\mathbb{A}$, $\mathbb{B}$, and $\mathbb{Q}$.

For this paper, the background ions are assumed immobile while the electron distribution function is evolved. The above equations are non-dimensionalized as
\begin{equation}
    t=\tilde{t}\omega_{pe}, \ \ \ x=\frac{\tilde{x}}{\lambda_D}, \ \ \ v=\frac{\tilde{v}}{v_{te}}, \ \ \ f=\tilde{f} \frac{v_{te}}{n_e}, \ \ \ E=\tilde{E}\frac{e\lambda_D}{T_e},
\end{equation}
where tilde variables denote dimensional quantities, $m_e$ is the electron mass, $n_e$ is the reference electron density, $e$ is the elementary charge, $T_e$ is the reference electron temperature, $\omega_{pe}=\sqrt{4\pi e^2 n_e/m_e}$ is the electron plasma frequency, $v_{te}=\sqrt{T_e/m_e}$ is the electron thermal velocity, and $\lambda_D=v_{te}/\omega_{pe}$ is the electron Debye length.

\section{Numerical experiments}
\label{sec:numerics}
In this section, the full-order model (FOM) are compared against reduced-order model (ROM) using standard electrostatic benchmark problems like Landau damping, two-stream instability and bump-on tail instability by solving the Vlasov-Amp\`ere equations. Since the ROM represents the low-rank representation of the spatial-velocity correlations for the distribution function, single species 1D1V problems are sufficient for this report. Note that the number of ranks ($r$) used by TDB will be set equal to the number of ranks used by CTDB but since CTDB evolves the first three Legendre modes independently from the TDBs, the rank of the reduced-order representation for the higher Legender modes is equal to $r-3$ instead. Here, the fourth-order Runge-Kutta time integrator is used to evolved the Legendre coefficients or TDBs. For periodic boundary conditions, the spatial derivative will be done in Fourier space using Fast Fourier transform (FFT). Note that for the single species test cases here, $q$ and $m$ will be set as 1, unless stated otherwise. All numerical simulations in this paper are computed on a HP Zbook laptop with 11th Gen Intel(R) Core(TM) i7-1185G7 @ 3.00GHz processor with 32.0 GB of RAM.

\subsection{Landau damping} \label{subsect:landau}
\begin{figure} 
    \centering
    \includegraphics[width=0.8\linewidth]{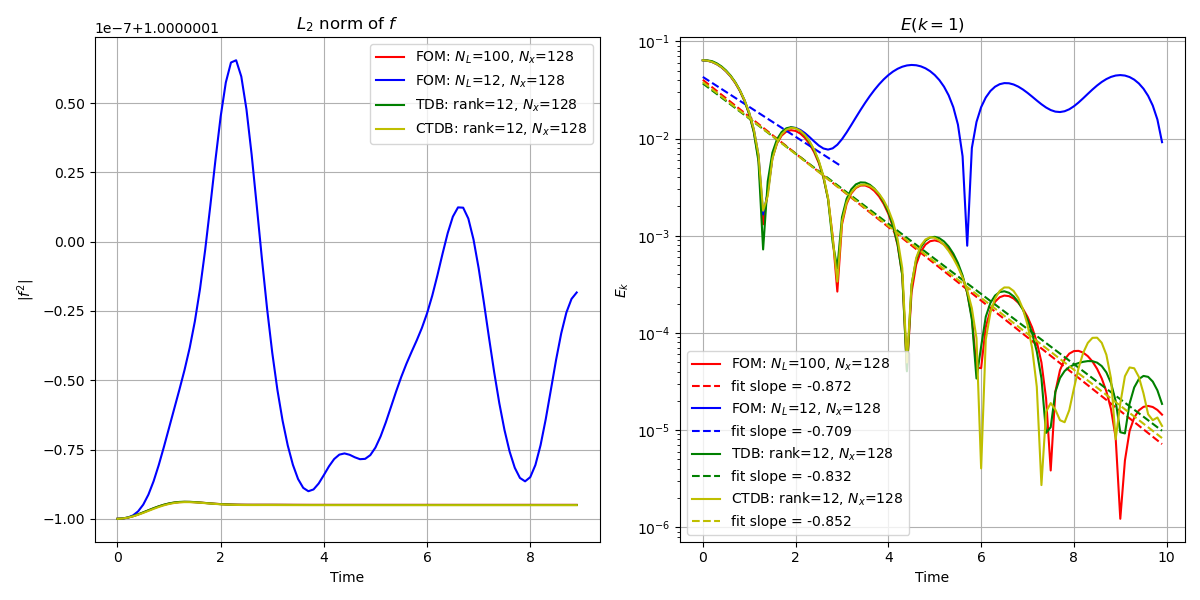}
    \caption{(a) Left panel shows the evolution of the $L^2$ norm of $f$ with time. (b) Right panel compares the evolution of the first Fourier mode of the electric field with time among the various models used. CTDB has closer and longer initial agreement with FOM in terms of damping rate as compared to TDB. Unlike ROMs, FOM at low number of Legendre modes suffer from early recurrence.}
    \label{fig:Landau_f2_Efield}
\end{figure}

The initial electron distribution function is defined as
\begin{equation}
    f(x,v,t=0)=\frac{1}{\sqrt{2\pi}}\exp\left(-\frac{v^2}{2}\right)\left[1+\epsilon \cos\left(\frac{2\pi}{L}kx\right) \right]
\end{equation}
where $k=1$ and perturbation amplitude set to $\epsilon=10^{-3}$. $N_x=128$ spatial grid points are used and $N_L=100$ Legendre modes are used for this problem. The domain has a spatial length of $2\pi$ and the velocity bounds for the Legendre representation are set from -5 to 5. The number of ranks used for TDB and CTDB is 12. The artificial diffusion coefficient is set to $\nu_s=50$ for all of the models employed and the cutoff value for JAX's pseudo-inverse is set to $10^{-6}$ here. The left diagram of Fig. \ref{fig:Landau_f2_Efield} shows the time evolution of $||f(:,:,t)||^2_{L^2(\Omega)}/||f(:,:,0)||^2_{L^2(\Omega)}$ which remains at an almost constant value of 1 for all the different methods employed. As for the right diagram of Fig. \ref{fig:Landau_f2_Efield}, FOM with $N_L=100$, TDB and CTDB are able to produce good initial damping rate close to $\gamma_{damp}=-0.85$ predicted by Landau damping theory \cite{MANZINI201682}. However, from Table \ref{tab:Landau_conservation}, TDB is unable to produce good conservation up to machine precision as compared to FOM and CTDB.

For a computational performance study involving Landau damping, a reference discretization was first used to determine a reduced-order representation that exhibits stable and sufficiently accurate behavior for both TDB and CTDB. This is done by choosing $N_L=256$, $r=12$ and higher $\nu_s=100$ since the number of Legendre modes used is almost twice as compared to previous study. The number of Legendre modes and its corresponding reduced-order rank are then fixed for this performance study. The spatial resolution ($N_x$) is then varied for both the FOM and ROM while maintaining the same number of Legendre modes. This setup provides a controlled comparison of the computational performance of the ROM relative to the FOM at a fixed compression ratio ($N_L/r$) as the spatial resolution is increased.

\begin{figure}
    \centering
    \includegraphics[width=0.8\linewidth]{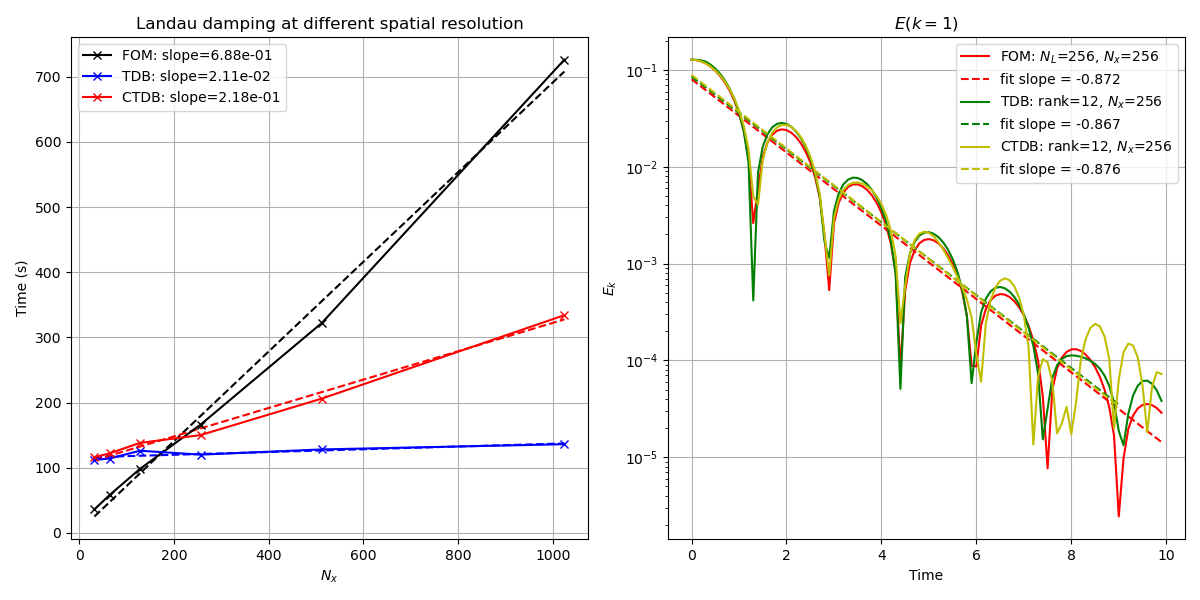}
    \caption{(a) Left diagram shows the performance of different models at varying spatial resolution. (b) Right diagram compares the damping rate for one of the spatial resolution of $N_x=256$ used.}
    \label{fig:landau_timing}
\end{figure}

As the solver is implemented using JAX with just-in-time (JIT) compilation and JAX employs asynchronous dispatch \cite{JAX2018github} where the first execution of a JIT-compiled function includes compilation overhead, wall-clock times are measured for the complete simulation instead. For a fixed compression ratio ($N_L/r$), ROM should perform faster than FOM at higher spatial resolution since the former scales with r while the latter scales with $N_L$. This can be seen in Fig. \ref{fig:landau_timing} where the ratio of the linear slope of FOM ($\sim 0.688$) to TDB ($\sim 0.0211$) is greater than 20, similar to the ratio for $N_L/r$. As for CTDB, it does not scale with $r$ but similar to TDB, it performs better than FOM at higher spatial resolution. 

However, it should be noted that at higher spatial resolution, the time interval over which both TDB and CTDB remains in close agreement with FOM decreases even at fixed rank. This may be attributed to resolution of finer spatial structures associated with the phase-mixing dynamics at higher spatial resolution, leading to more complex correlation between $x$ and $v$, hence, the fixed rank is less able represents these $x-v$ correlations. Additionally, the reported timings here represent an end-to-end computational cost which includes compilation and input/output overhead and should not be interpreted as a measurement of the asymptotic execution-time scaling of the already-compiled solvers. Instead, they provide a practical comparison of the computational cost between FOM and ROM, allowing one to potentially save up on computational cost when using ROM instead of FOM at higher spatial resolution.

\begin{figure}
    \centering
    \includegraphics[width=0.8\linewidth]{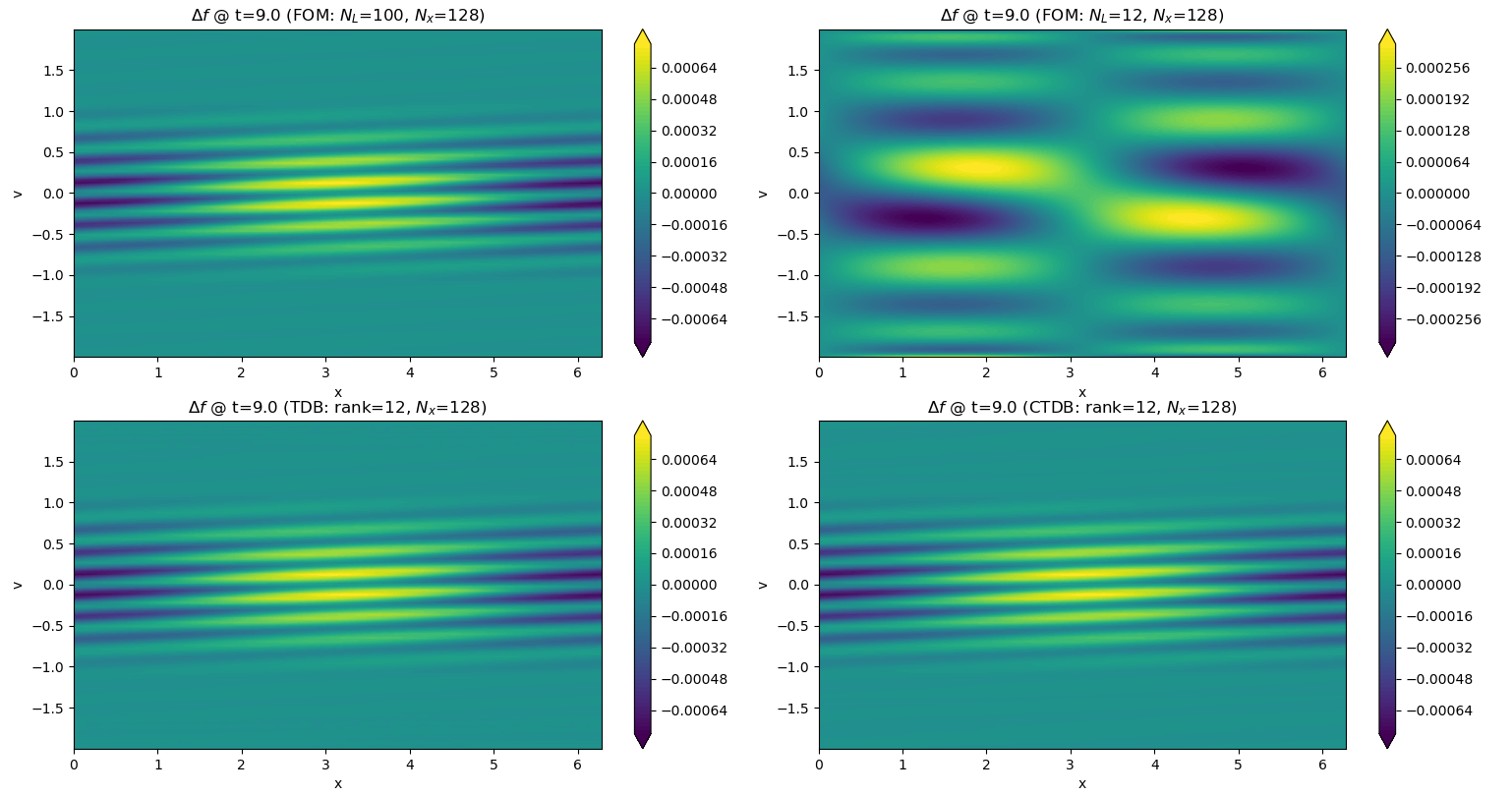}
    \caption{Comparison of Full-order model (FOM), TDB and CTDB methods in terms of changes in $f$ between start and end times. FOM with same number of Legendre modes as TDB's ranks is also included as reference and unlike the ROMs, it is unable to capture the finer $(x-v)$ structures.}
    \label{fig:Landau_contour}
\end{figure}

\begin{table}[]
    \centering
    \begin{tabular}{|c|c|c|c|}
    \hline
     Conservation & Charge & Current & Energy \\
    \hline
     FOM: $N_L=100$, $N_x=128$ & -1.15e-14 & -1.33e-14 & -5.55e-14 \\
     \hline
     FOM: $N_L=12$, $N_x=128$ & -8.88e-16 & 0.0 & 1.20e-14  \\
     \hline
     TDB: $r=12$, $N_x=128$ & -4.70e-8 & -4.85e-8 & -7.29e-8 \\
     \hline
     CTDB: $r=12$, $N_x=128$ & -3.55e-15 & -1.30e-19 & -2.22e-15 \\
     \hline
    \end{tabular}
    \caption{Comparison of charge, current and energy conservation for Landau damping test case.}
    \label{tab:Landau_conservation}
\end{table}

\subsection{Two-stream instability}
\begin{figure}
    \centering
    \includegraphics[width=0.8\linewidth]{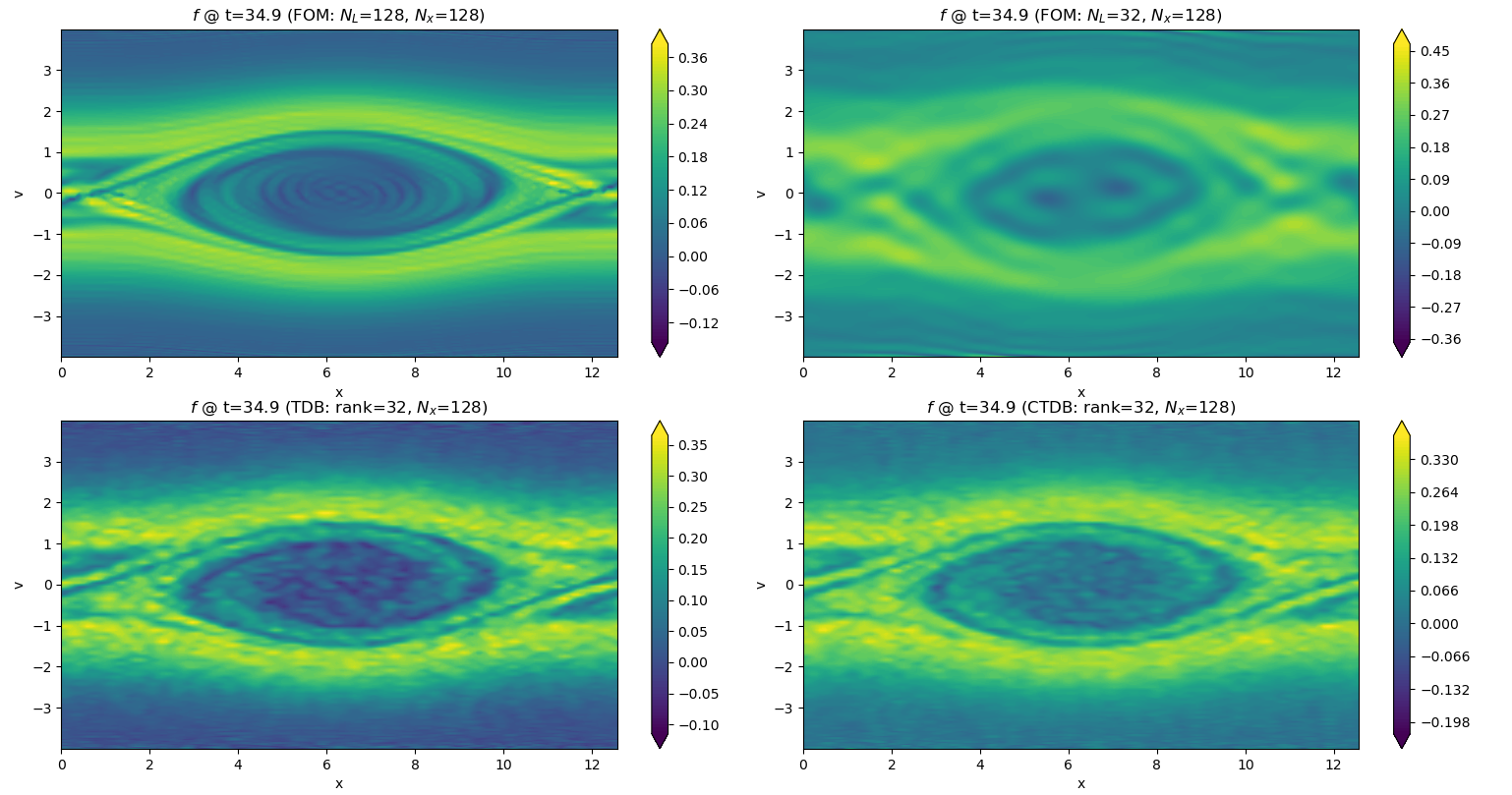}
    \caption{Comparison of Full-order model (FOM), TDB and CTDB methods. FOM with same number of Legendre modes as TDB's ranks is also included as reference although it is unable to capture the finer $(x-v)$ structures unlike ROMs.}
    \label{fig:Two_stream_contour}
\end{figure}

To simulate the two-stream instability, the electron distribution function is initialized as follows \cite{issan2026mixedhermitelegendrespectralmethod},
\begin{equation}
    f(x,v,t=0)=\frac{1}{\sqrt{2\pi}}v^2 \exp\left(-\frac{v^2}{2}\right)\left[1+\epsilon \cos\left(\frac{2\pi}{L}kx\right) \right]
\end{equation}
where $k=1$ and perturbation amplitude set to $\epsilon=10^{-2}$. $N_x=128$ spatial grid points are used and $N_L=128$ Legendre modes are used for this problem. The number of ranks used for TDB and CTDB is 32. The artificial diffusion coefficient is set to $\nu_s=1$ for all of the models employed and the cutoff value for JAX's pseudo-inverse is set to $10^{-5}$ here. The domain has a spatial length of $4\pi$ while the velocity bounds for the Legendre representation are set from -4 to 4. The simulation is run to $T=35$ that is well into the nonlinear phase of the dynamics. Similarly to Landau damping, in Fig. \ref{fig:Two_stream_contour}, the FOM at low $N_L=32$ is less able to capture the finer $(x-v)$ structures unlike ROMs. 

\begin{figure}
    \centering
    \includegraphics[width=0.8\linewidth]{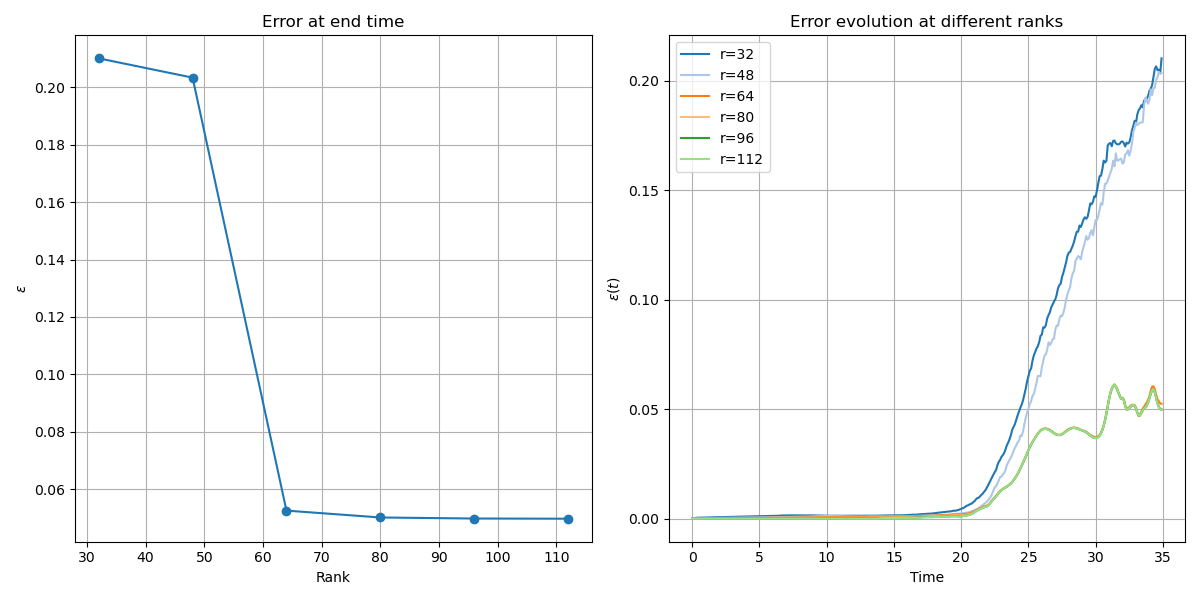}
    \caption{(a) Left diagram compares the final relative error of CTDB with repect to FOM at different rank. (b) Right diagram illustrates the time evolution of the same relative error for CTDB at different ranks for the two-stream instability test case.}
    \label{fig:two_stream_error_vs_rank}
\end{figure}

The relative error between the CTDB and FOM is also computed using $L^2$ norm for their deviation in $f$ which is described as follows,
\begin{equation}
    \epsilon(t)=\frac{||f_{FOM}(x,v,t) - f_{ROM}(x,v,t)||_2}{||f(x,v,t)||_2}
\end{equation}
The error between CTDB and FOM at simulation end time are then compared across different ranks in the left diagram of Fig. \ref{fig:two_stream_error_vs_rank}. As the rank increases, the error decreases before stagnating as the rank approaches the total number of Legendre modes used for FOM. The right diagram of Fig. \ref{fig:two_stream_error_vs_rank} shows the evolution of the errors for different ranks and they generally remains small until $t>18$ where the dynamics starts to become more nonlinear.

\begin{figure}
    \centering
    \includegraphics[width=0.8\linewidth]{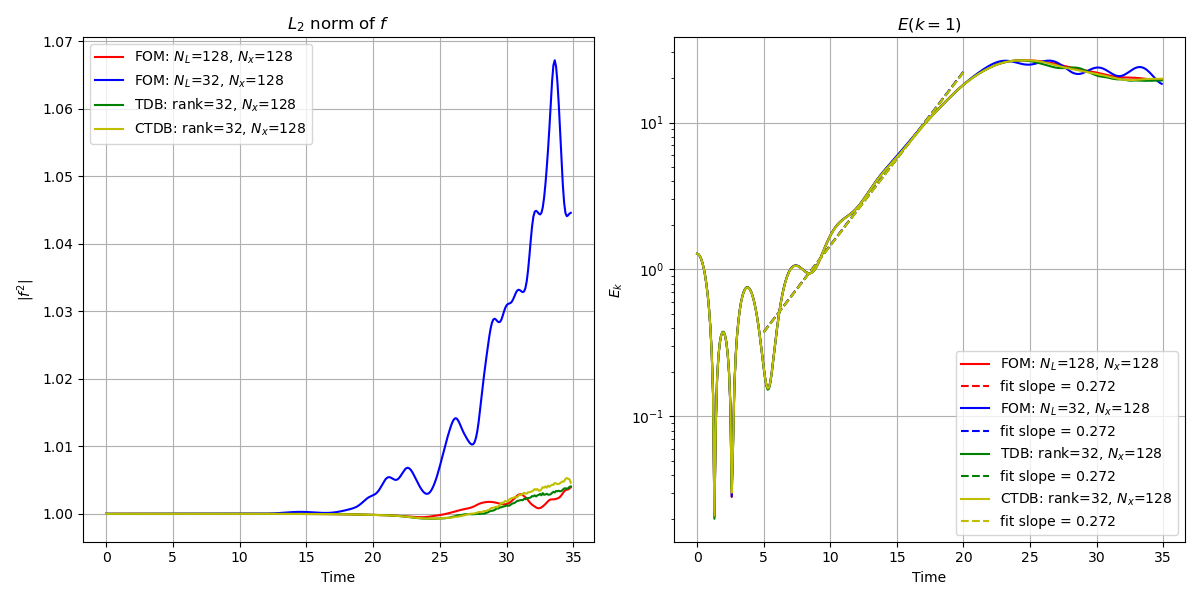}
    \caption{(a) Left panel depicts the evolution of the $L^2$ norm of $f$ with time. (b) Right panel compares the evolution of the first Fourier mode of the electric field with time among the various models used and all of them show similar growth rate.}
    \label{fig:Two_stream_f2_Efield}
\end{figure}

\begin{table}[]
    \centering
    \begin{tabular}{|c|c|c|c|}
    \hline
     Conservation & Charge & Current & Energy \\
    \hline
     FOM: $N_L=128$, $N_x=128$ & -1.78e-15 & -3.55e-15 & 2.13e-14 \\
     \hline
     FOM: $N_L=32$, $N_x=128$ & 3.55e-15 & 0.0 & 1.07e-14   \\
     \hline
     TDB: $r=32$, $N_x=128$ & -4.54e-3 & -9.24e-3 & -2.27e-2\\
     \hline
     CTDB: $r=32$, $N_x=128$ & -1.24e-14 & 1.10e-16 & -3.02e-13 \\
     \hline
    \end{tabular}
    \caption{Comparison of charge, current and energy conservation for two-stream instability test case.}
    \label{tab:Two_stream_conservation}
\end{table}

\subsection{Bump-on tail instability}
\begin{figure}
    \centering
    \includegraphics[width=0.8\linewidth]{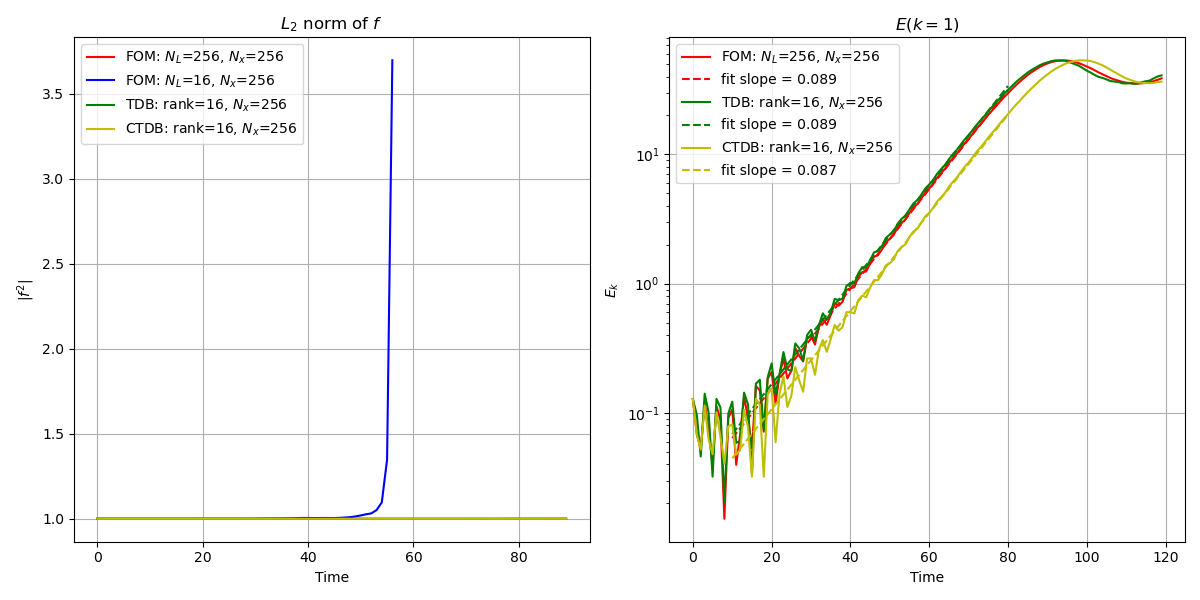}
    \caption{(a) Left panel illustrates the evolution of the $L^2$ norm of $f$ with time and ROMs seem to be more stable than using FOM with low number of Legendre modes of 19. (b) Right panel compares the evolution of the first Fourier mode of the electric field with time among the various models used. ROMs generally agree well with FOM at $N_L=256$ in terms of growth rate while FOM at low $N_L=16$ has become unstable at $t\geq40$.}
    \label{fig:bump_f2_Efield}
\end{figure}

\begin{figure}
    \centering
    \includegraphics[width=0.8\linewidth]{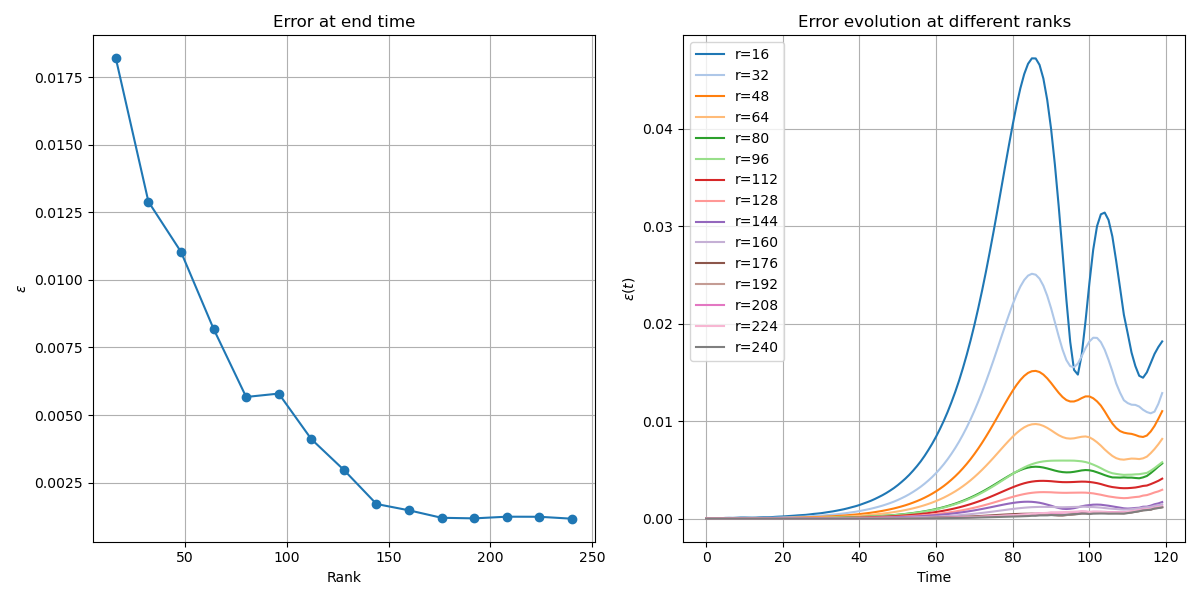}
    \caption{(a) Left diagram compares the final relative error of CTDB with repect to FOM at different rank. (b) Right diagram shows the time evolution of the same relative error for CTDB at different ranks for the bump-on tail instability problem.}
    \label{fig:bump_error_vs_rank}
\end{figure}

For the bump-on tail instability, the initial electron distribution function is formulated as follows,
\begin{equation}
    f(x,v,t=0)=\frac{1-n_{beam}}{\sqrt{2\pi}}v^2 \exp\left(-\frac{v^2}{2}\right)\left[1+\epsilon \cos\left(\frac{2\pi}{L}kx\right) \right]
\end{equation}
where $k=1$, $n_{beam}=0.01$ and perturbation amplitude set to $\epsilon=10^{-4}$. $N_x=256$ spatial grid points are used and $N_L=256$ Legendre modes are used for this problem. The number of ranks used for TDB and CTDB is 16. The artificial diffusion coefficient is set to $\nu_s=1$ for all of the models employed and the cutoff value for JAX's pseudo-inverse is set to $10^{-6}$ here. The domain has a spatial length of $20\pi$ while the velocity boundaries for this problem are set from -5 to 15. From Fig. \ref{fig:bump_f2_Efield}, all the test cases except for FOM with 16 Legendre modes produce good growth rate as compared to that predicted by analytical results of 0.0897 \cite{issan2026mixedhermitelegendrespectralmethod}. FOM at low $N_L=16$ has become unstable from $t\geq 40$ as seen in its exponential growth in $L^2$ norm for $f$ in the left diagram of Fig. \ref{fig:bump_f2_Efield}. Similarly to two-stream instability, the left diagram in Fig. \ref{fig:bump_error_vs_rank} shows the reduction in final $L^2$-norm error between CTDB and FOM before stagnating as $r$ approaches $N_L$ used.

Additionally, CTDB seems to have additional stability property as compared to using FOM with lower number of Legendre modes. For instance, from Fig. \ref{fig:bump_f2_Efield}, at $t>20$, there is a net increase for $L^2$ norm for $f$ when FOM with $N_L=19$ is used. In contrast, the $L^2$ norm for $f$ for ROMs remains stable and at similar level as the FOM with $N_L=256$. This can also be seen from the right diagram of Fig. \ref{fig:bump_error_vs_rank} where the relative error between CTDB and FOM increases exponentially at $t>20$, especially at lower rank, but CTDB manages to stabilize it after $t>90$.

\begin{figure}
    \centering
    \includegraphics[width=0.8\linewidth]{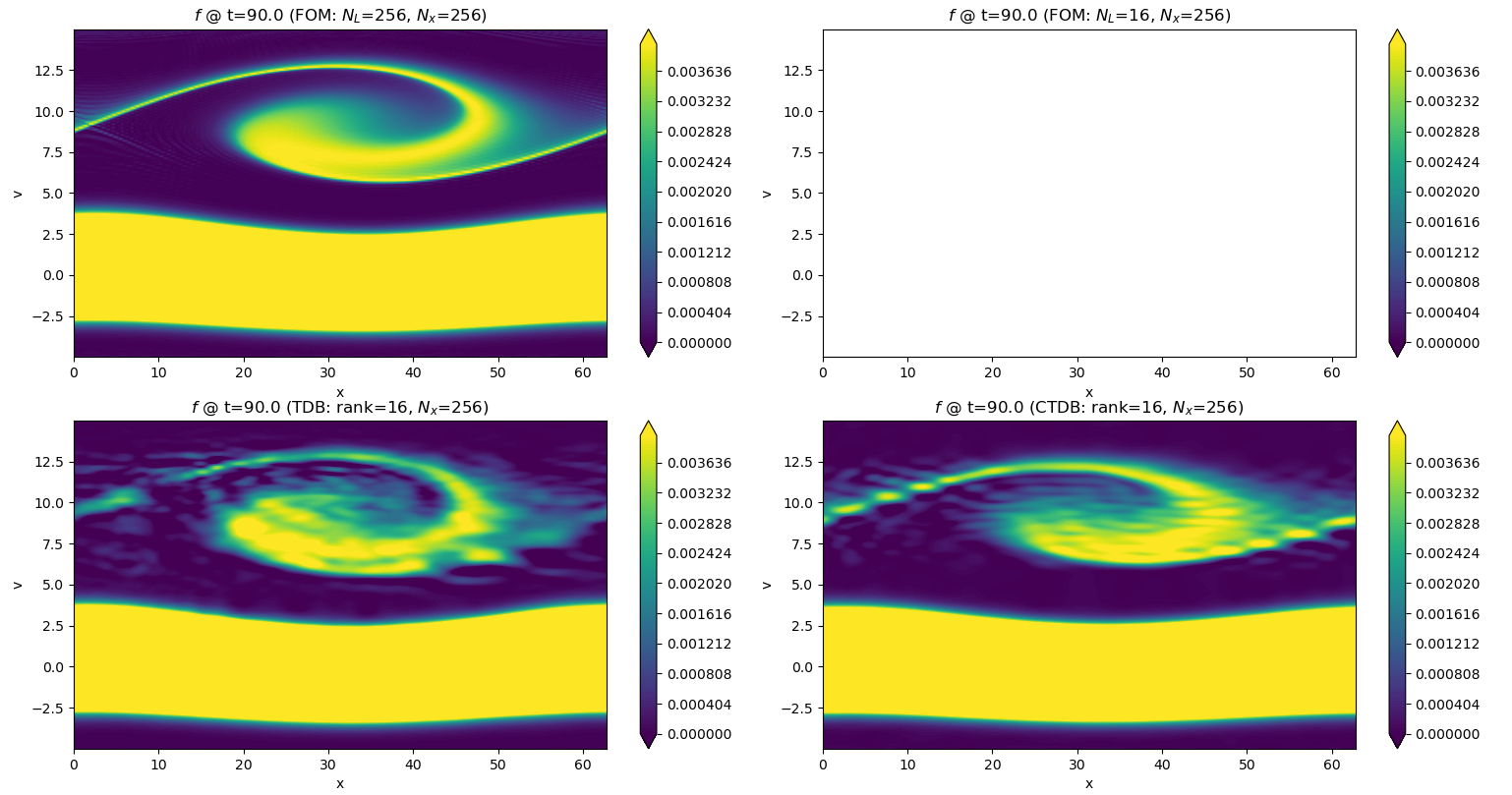}
    \caption{Comparison of Full-order model (FOM), TDB and CTDB methods. FOM with same number of Legendre modes as TDB's ranks is also included as reference although it has already become unstable.}
    \label{fig:Bump_contour}
\end{figure}

\begin{table}[]
    \centering
    \begin{tabular}{|c|c|c|c|}
    \hline
     Conservation & Charge & Current & Energy \\
    \hline
     FOM: $N_L=256$, $N_x=256$ & 2.84e-14 & 4.97e-13 & 1.78e-12 \\
     \hline
     FOM: $N_L=16$, $N_x=256$ & Nan & Nan & Nan   \\
     \hline
     TDB: $r=16$, $N_x=256$ & 4.94e-5 & 4.43e-4 & 7.82e-3 \\
     \hline
     CTDB: $r=16$, $N_x=256$ & -5.68e-14 & -6.02e-13 & -4.19e-12 \\
     \hline
    \end{tabular}
    \caption{Comparison of charge, current and energy conservation for bump-on tail instability test case. Note that current conservation will be up to machine precision for both FOM and CTDB when Vlasov-Poisson equations are solved instead.}
    \label{tab:Bump_conservation}
\end{table}

\section{Conclusion}
\label{sec:conclusion}
In this paper, a conservative low-rank reduced-order model for the Legendre--Fourier spectral discretization of the Vlasov--Amp\`ere system is presented. Following the CTDB framework \cite{golden2026}, the first three Legendre coefficients, which carry the density, momentum, and energy, are split from the expansion and evolved exactly, while the remaining Legendre modes are approximated by a time-dependent low-rank factorization whose Legendre and spatial bases are evolved separately. For single-species 1D1V problems this reduces the storage from $\mathcal{O}(N_L N_x)$ to $\mathcal{O}(r(N_L + N_x))$. Closed-form evolution equations for the factors follow from a variational principle, so no offline training is required. Writing the full-order model as a matrix differential equation shows that the conservation laws are independent of how the higher Legendre modes are approximated, and that the ROM inherits the $L^2$ balance of the full-order model. Without the splitting, the low-rank approximation does not conserve charge, current, and energy, whereas CTDB conserves them to near machine precision. FOM and ROMs are tested on benchmark electrostatic problems, and the ROM displays better accuracy and/or stability than a FOM with a comparably small number of Legendre modes. Increasing the rank reduces the deviation of the ROM from the FOM, at the cost of computational performance and memory. Future work will adopt the full CTDB basis dynamics of \cite{golden2026}, including Tikhonov regularization, evolved Cholesky factors, and symplectic time integration, which conserve energy and basis orthonormality exactly, and will address higher-dimensional and magnetized test cases.

\appendix
\section{Conservation laws}
\label{app:conservation}
Using $\int v^k\phi^s_n\,dv$ for $k \leq 2$, the total particle number of species $s$, the total momentum, and the total energy of the discrete system are
\begin{subequations}\label{eq:cons_invariants}
\begin{align}
    &N^s = \Delta x \sqrt{2\alpha^s}\; \mathbf e_0^\top\mathbf C^s\mathbf 1, \\
    &P   = \Delta x \sum_s m^s\sqrt{2\alpha^s}\Big(u^s\mathbf e_0 + \frac{\alpha^s}{\sqrt3}\,\mathbf e_1\Big)^{\!\top}\mathbf C^s\mathbf 1, \\
    &W   = \Delta x \sum_s \frac{m^s}{2}\sqrt{2\alpha^s}\Big[\Big((u^s)^2 + \frac{(\alpha^s)^2}{3}\Big)\mathbf e_0 + \frac{2u^s\alpha^s}{\sqrt3}\,\mathbf e_1 
         + \frac{2(\alpha^s)^2}{3\sqrt5}\,\mathbf e_2\Big]^{\!\top}\mathbf C^s\mathbf 1
             + \Delta x\, \frac{\epsilon_0}{2}\,\mathbf E^\top\mathbf E .
\end{align}
\end{subequations}
Contracting Eq.~\eqref{eq:Legendre_evolve_matrix} with $\mathbf e_k^\top$ on the left and $\mathbf 1$ on the right gives
\begin{equation}\label{eq:cons_contract}
    \frac{d}{dt}\,\mathbf e_k^\top\mathbf C^s\mathbf 1
    = -\mathbf e_k^\top\mathbb A^s\mathbf C^s\,\mathbb D\mathbf 1
      + \frac{q^s}{m^s\alpha^s}\,\mathbf e_k^\top\mathbb B\mathbf C^s\mathbf E
      + \mathbf e_k^\top\mathbb Q^s\mathbf C^s\mathbf 1 .
\end{equation}
For $k\le 2$ the first term vanishes because $\mathbb D\mathbf 1 = \mathbf 0$, the last term vanishes because $n(n-1)(n-2)=0$, and, with $\gamma_k = 0$, $\mathbf e_0^\top\mathbb B = \mathbf 0$, $\mathbf e_1^\top\mathbb B = \sqrt3\,\mathbf e_0^\top$, and $\mathbf e_2^\top\mathbb B = \sqrt{15}\,\mathbf e_1^\top$. Therefore
\begin{subequations}\label{eq:cons_rates}
\begin{align}
    &\frac{d}{dt}\mathbf e_0^\top\mathbf C^s\mathbf 1 = 0,\
    &\frac{d}{dt}\mathbf e_1^\top\mathbf C^s\mathbf 1 = \frac{\sqrt3\,q^s}{m^s\alpha^s}\,\mathbf e_0^\top\mathbf C^s\mathbf E,\
    &\frac{d}{dt}\mathbf e_2^\top\mathbf C^s\mathbf 1 = \frac{\sqrt{15}\,q^s}{m^s\alpha^s}\,\mathbf e_1^\top\mathbf C^s\mathbf E .
\end{align}
\end{subequations}
The first relation gives $\dot N^s = 0$ and removes the $\mathbf e_0$ contributions from $\dot P$ and $\dot W$. Substituting the other two and using Eqs.~\eqref{eq:cons_rhoJ} and \eqref{eq:Ampere_discrete},
\begin{align}
    \dot P &= \Delta x\sum_s \boldsymbol\rho^{s\top}\mathbf E
              = \Delta x\left(\epsilon_0\mathbb D^\top\mathbf E - \rho_0 \mathbf{1}\right)^{\top}\mathbf E \nonumber\
           = \Delta x\left(\epsilon_0\,\mathbf E^\top\mathbb D\mathbf E - \rho_0\,\mathbf 1^\top\mathbf E\right) = 0, \\
    \dot W &= \Delta x\left(\mathbf J^\top\mathbf E + \epsilon_0\,\mathbf E^\top\dot{\mathbf E}\right) \nonumber\
           = \Delta x\left(\mathbf J^\top\mathbf E - \mathbf E^\top\mathbf J + c\,\mathbf E^\top\mathbf 1\right) = 0 .
\end{align}
The momentum balance uses the skew-symmetry of $\mathbb{D}$, the zero mean of $\mathbf{E}$, and the discrete Gauss law $\boldsymbol\rho = \epsilon_0\mathbb D^\top\mathbf E$. The latter holds for all time if it holds initially: the $k=0$ row of Eq.~\eqref{eq:Legendre_evolve_matrix} has no field term and gives $\dot{\boldsymbol\rho} = -\mathbb{D}^\top \mathbf{J}$, so that $\frac{d}{dt}(\epsilon_0\mathbb D^\top\mathbf E - \boldsymbol\rho) = -\mathbb D^\top\mathbf J + c\,\mathbb{D}^\top\mathbf{1} + \mathbb D^\top\mathbf J = 0$.

\section*{Declaration of generative AI and AI-assisted 
technologies in the manuscript preparation process}

During the preparation of this work, the authors used 
Claude to assist with language refinement, 
technical discussions, and code debugging. The authors 
reviewed and verified the output, edited it as needed, 
and take full responsibility for the content of the 
published article.

\bibliographystyle{ieeetr}
\bibliography{refs}
\end{document}